\documentclass{amsart}
\usepackage[backend=biber,style=alphabetic,sorting=nyt]{biblatex}

\usepackage{amssymb, amsmath,amsthm}

\usepackage{tikz-cd}
\usepackage{tikz}

\newtheorem{theorem}{Theorem}[section]
\newtheorem{proposition}[theorem]{Proposition}
\newtheorem{corollary}[theorem]{Corollary}
\newtheorem{lemma}[theorem]{Lemma}
\theoremstyle{definition}
\newtheorem{definition}[theorem]{Definition}

\title{Lifting representations of fundamental groups}
\author{Luke Wiljanen}
\address{The Ohio State University}
\email{wiljanen.2@osu.edu}
\date{\today.}

\begin{document}

\begin{abstract}
We prove a lifting theorem for residual representations of geometric \'etale fundamental groups of geometrically connected varieties over characteristic zero fields. We also show a Galois reduction theorem for representations of the \'etale fundamental groups of a Godeaux-Serre variety with split fundamental exact sequence for all but finitely many residual characteristics.
\end{abstract}

\maketitle

\tableofcontents

\section{Introduction}

Let $X$ be a smooth, geometrically connected variety over a field $F$, and let $\pi_1(X)$ be the \'etale fundamental group of $X$. The motivating problem of this paper is to study when a representation $\bar{\rho} : \pi_1(X) \to GL_n(\bar{\mathbb{F}}_\ell)$ lifts to characteristic zero.

In {\cite{MR4278666}}, Litt shows that $\ell$-adic representations of arithmetic fundamental groups are highly constrained. We are interested in the approaching the question from the opposite direction. Namely, we would like to show that there are cases where we can produce $\ell$-adic representations of arithmetic fundamental groups.

We now describe some of the results known for schemes and varieties over finite fields. Maybe the most elegent result for schemes over finite fields is the following result of Artin-Schreier theory due to B\"ockle and Emerton-Kisin.

\begin{theorem}[{\cite[Theorem 1.7]{BOCKLE2003310}}{\cite[Theorem 0.2]{MR1829753}}]\label{theoremLiftingAffineFiniteFields}
Let $X$ be an affine Noetherian scheme over $\mathbb{F}_p$. Then, any residual representation \[ \bar{\rho} : \pi_1(X) \to GL_n(\bar{\mathbb{F}}_p) \] lifts to characteristic zero.
\end{theorem}

One limitation of this result is that it does not describe what happens for residual characteristics $\ell \neq p$. In {\cite{MR1818381}}, de Jong formulated a conjecture about finite geometric monodromy. Gaitsgory proved de Jong's conjecture for $p \neq 2$ {\cite{MR2342444}}. Assuming the conjecture, de Jong showed that for $\ell$ not dividing $n$, geometrically irreducible representations \[ \pi_1(X) \to GL_n(\bar{\mathbb{F}}_\ell), \] where $X$ is a smooth curve over a finite field of characteristic $p$, have deformation rings of fixed determinant that are finite flat complete intersections over $\mathcal{O}$ {\cite[Theorem 3.5]{MR1818381}}. Flatness of deformation rings implies that there are characteristic zero lifts {\cite[Proposition 2.2(i)]{MR2551764}}. Showing that the deformation rings were complete intersections was motivated by the celebrated work of Wiles and Taylor-Wiles {\cite{MR1333035,MR1333036}}. Representations of the fundamental group of curves over finite fields are also studied by B\"ockle, Harris, Khare, and Thorne {\cite{MR4018263}}. Cadoret lifts absolutely irreducible rank-$r$ representations of the fundamental groups of higher dimensional smooth varieties over finite fields for all large primes $\ell \gg_r 0$ {\cite[\S 5.5.2]{MR4327949}}.

In this paper, we prove a characteristic zero analogue of Proposition~\ref{theoremLiftingAffineFiniteFields}. The analogue we prove is motivated by the ultraproduct philosophy of Cadoret, producing lifts for all large $\ell$, but the proof is mostly algebro-geometric and ring theoretic.

\begin{theorem}[Corollary~\ref{corollaryLiftingGeometric}]
If $X$ is a connected complex variety and $n \geq 1$ is a positive integer, then there exists a constant $N = N(X,n)$ such that if $\ell \geq N$ is prime, every representation \[ \bar{\rho} : \pi_1(X) \to GL_n(\bar{\mathbb{F}}_\ell) \] lifts to characteristic zero.
\end{theorem}

This result is an important first step in understanding whether residual representations of fundamental groups of varieties lift to characteristic zero. If $X$ is a smooth, geometrically connected variety over a field $F$ of characteristic zero and \[ \bar{\rho} : \pi_1(X) \to GL_n(\bar{\mathbb{F}}_\ell) \] is a residual representation that lifts to characteristic zero, then $\bar{\rho}|_{\pi_1(X_{\bar{F}})}$ also lifts to characteristic zero. Thus, if $\bar{\rho}|_{\pi_1(X_{\bar{F}})}$ does not lift to characteristic zero, then the representation $\bar{\rho}$ also does not lift to characteristic zero. The above result shows that this obstruction may only happen for small primes $\ell$.

In {\cite[Remark 7.27]{conti2026liftinggaloisrepresentationskummer}}, the authors ask for a proof of a lifting result regarding representations of the \'etale fundamental group of smooth projective complex curves using the presentation of the fundamental group. While the approach taken here does not seem to be fully in line with their desired method, it does use the existence of such a presentation in a crucial way. So, we hope it may be of interest.

Lifting representations of \'etale fundamental groups has also been studied extensively in the setting of lifting Galois representations. If $F$ is a field, then the absolute Galois group $\Gamma_F$ can be identified with the \'etale fundamental group $\pi_1(\mathrm{Spec}(F))$. There is particular interest in this question when $F$ is a number field. In 1987, Serre proposed that every odd irreducible residual representation \[ \bar{\rho} : \Gamma_{\mathbb{Q}} \to GL_2(\bar{\mathbb{F}}_\ell) \] is modular {\cite{MR885783}}. In particular, Serre's conjecture implies that such a $\bar{\rho}$ must have a characteristic zero lift. Serre's conjecture inspired many theorems of this kind. For example, Ramakrishna shows that many $2$-dimensional Galois representations lift to characteristic zero {\cite{MR1719819,MR1935843}}. Ramakrishna's lifting methods were axiomatized by Taylor {\cite[Lemmas 1.1, 1.2]{MR1981033}}. Serre's conjecture was finally proven in 2009 by work of Khare and Wintenberger {\cite{MR2551763,MR2551764}}. The papers of Fahkruddin, Khare, and Patrikis produce characteristic zero lifts satisfying additonal geometric properties of residual Galois representations of number fields under fairly general assumptions {\cite{MR4332672}}, {\cite{MR4392460}}.

Another motivating conjecture in the study of Galois representations for number fields is the Fontaine-Mazur conjecture. The Fontaine-Mazur conjecture makes predictions about which $\ell$-adic Galois representations appear in \'etale cohomology groups of smooth projective varieties {\cite{MR1363495}}. The Fontaine-Mazur conjecture has an analogue for arithmetic fundamental groups called the relative Fontaine-Mazur conjecture. One can find a statement of this conjecture and a setting where the hypotheses of the conjecture are satisfied in Petrov's paper {\cite[Conjecture 1]{MR4568051}}. Since Galois deformation theory has been so successful in the resolution of Serre's conjecture {\cite{MR2551764}} and in the resolution of cases of the Fontaine-Mazur conjecture {\cite{MR2505297}}, we hope we will continue to see results coming out of this area.

Lifting Galois representations can also be studied for other fields. If $F$ is finite, then the absolute Galois group is isomorphic to $\widehat{\mathbb{Z}}$ and so characteristic zero lifts always exists. If $F = K(t)$ with $K$ algebraically closed, then $\Gamma_F$ is a free profinite group; this gives another setting where residual representions always lift to characteristic zero {\cite{MR1800587,MR1334484}}. If $F$ a $p$-adic number field, the structure of the framed deformation rings is well-understood. In particular, the framed deformation rings are flat $\mathcal{O}$-algebras. For example, one can see {\cite{MR4660960}} for the $\ell = p$ case and {\cite{MR3769675}} or {\cite{MR4190413}} for the $\ell \neq p$ case.

We now note that producing characteristic zero lifts for $\ell \gg 0$ is not a property that all profinite groups can enjoy. Indeed, liftability can fail tremendously.

\begin{proposition}[Proposition~\ref{propositionLiftingCounterexample}]\label{propositionIntroCounterexample}
There exists a profinite group $\Gamma$ such that given a positive integer $n \geq 2$, for all but finitely many primes $\ell$, there exists a continuous representation \[ \bar{\rho} : \Gamma \to GL_n(\mathbb{F}_\ell) \] that does not lift to characteristic zero.
\end{proposition}

To produce such a profinite group, we modify the example found in the proof of {\cite[Corollary 9.2.2]{MR4717077}} so that lifting can fail for all possible $n$ if $\ell \gg_n 0$. The proof relies on Jordan's classical theorem on finite subgroups of $GL_n(\mathbb{C})$ which states that such a group must have a large abelian normal subgroup whose index must divide a number depending only on $n$ {\cite{MR1581645}}.

Finding characteristic zero lifts is difficult in general. The counterexample in Proposition~\ref{propositionIntroCounterexample} is produced by exploiting finite subgroups. Since obstructions to lifting can arise even in the case of finite groups, it seems valuable to have an understanding of the deformation theory related to finite groups. A construction of Serre shows that every finite group can appear as the geometric fundamental group of a variety {\cite{MR98097}}. We call a smooth, geometrically connected variety $X$ a Godeaux-Serre variety if its geometric fundamental group is finite. Rungtanapirom shows that we can construct Godeaux-Serre varieties $X$ with a specified fundamental exact sequence {\cite[Theorem 2.3]{MR3806728}}.

\begin{theorem}[{\cite[Theorem 2.3]{MR3806728}}]
Let $F$ be a field, let $N$ be a finite group, let \[ 1 \to N \to \Gamma \to \Gamma_F \to 1 \] be a continuous extension of profinite groups. Then, there exists a smooth, geometrically connected projective variety $X$ over $F$ whose fundamental exact sequence \[ 1 \to \pi_1(X_{\bar{F}}) \to \pi_1(X) \to \Gamma_F \to 1 \] is isomorphic to the given extension. 
\end{theorem}

We say that a field $F$ satisfies Tate's theorem if for all open subgroups $\Omega \subseteq \Gamma_F$, we have that \[ H^2(\Omega, \mathbb{Q}/\mathbb{Z}) = 0.\] Tate showed that we may take $F$ to be a local or global field {\cite[Theorem 4]{MR450201}}. Finite fields also satisfy Tate's theorem.

In Section~\ref{sectionCliffordTheory}, we show a Galois reduction theorem for lifting residual representations \[ \pi_1(X) \to GL_n(\bar{\mathbb{F}}_\ell), \] with $\ell \gg 0$, of Godeaux-Serre varieties with split fundamental exact sequences over fields satisfying Tate's theorem. We show that we can associate Galois representations of finite extensions of $F$ such that the subfunctor of lifts with prescribed behavior on the geometric fundamental group can be described in terms of lifts of the associated Galois representations. Since the statement is rather long, we refer the reader to Theorem~\ref{GodeauxSerreLiftingDecomposition} for a precise statement. We state below a corollary of the Galois reduction theorem.

\begin{proposition}[Proposition~\ref{propositionGodeauxSerreLifting}]
Let $X$ be a Godeaux-Serre variety over a local field $F$, with a split fundamental exact sequence. Then, for all $\ell$ not dividing $\# \pi_1(X_{\bar{F}})$, every representation \[ \bar{\rho} : \pi_1(X) \to GL_n(\bar{\mathbb{F}}_\ell) \] lifts to characteristic zero.
\end{proposition}

The proof of our Galois reduction theorem uses the ideas developed in the Clifford theory section of the paper of Clozel, Harris, and Taylor {\cite{MR2470687}}. This argument is fleshed out more in Booher's paper {\cite[\S 6]{MR3875451}}. The key idea we add to the argument is identifying that we can use Tate's theorem as a substitute for the concrete cohomology calculations they use to extend absolutely irreducible representations. The idea to extend absolutely irreducible representations from a geometric fundamental group to the arithmetic fundamental group is featured in Litt's paper {\cite[Theorem 3.1.5]{MR4278666}}. We also take inspiration from Suh Hyun Choi's lifting ring decomposition theorem {\cite[Proposition 2.6]{MR3622123}}.

\subsection{Acknowledgements}

This material is based upon work supported by the National Science Foundation under Award No. DMS-2231565. I am grateful for their support which gave me the opportunity to focus on this project.

I would like to thank the mathematics community at OSU for helpful conversations and support. I would also like to thank my advisor Stefan Patrikis for numerous helpful discussions and suggestions.

This paper is human written. No AI tools were used in the drafting or math generation of this paper. Some references were found via the ``AI Overview'' summary of Google Search results.

\section{Basic notions and preliminaries}

In this section, we describe some of the basic objects and definitions we use for our main results. In Subsection~\ref{subsectionLiftingDefinition}, we describe what we mean when we say that a representation lifts to characteristic zero and show that representations of general profinite groups will not always have this property. In Subsection~\ref{subsectionLiftingFunctors}, we define the lifting and deformation functors. We then introduce a subfunctor of the lifting functor that we will use in our study of Godeaux-Serre varieties. We show how this subfunctor relates to the usual lifting functor in Proposition~\ref{liftingFunctorDecomposition}.

\subsection{Lifting to characteristic zero}\label{subsectionLiftingDefinition}

Let $\bar{\mathbb{Z}}_\ell$ be the integral closure of $\mathbb{Z}_\ell$ in $\bar{\mathbb{Q}}_\ell$. The ring $\bar{\mathbb{Z}}_\ell$ is a valuation ring, and the units $\bar{\mathbb{Z}}_\ell^{\times}$ are open in $\bar{\mathbb{Z}}_\ell$. If $G$ is a smooth group scheme over $\mathbb{Z}$, we can topologize $G(\bar{\mathbb{Z}}_\ell)$ as in Brian Conrad's paper {\cite[Proposition 3.1]{MR2985010}}.

\begin{definition}
Let $\Gamma$ be a topological group which is either a profinite group or a finitely generated discrete group, let $G$ be a smooth group scheme over $\mathbb{Z}$, and let \[\bar{\rho} : \Gamma \to G(\bar{\mathbb{F}}_\ell)\] be a continuous representation. We say that $\bar{\rho}$ lifts to characteristic zero if there exists a continuous representation \[ \rho : \Gamma \to G({\bar{\mathbb{Z}}}_\ell) \] such that the reduction of $\rho$ is equal to $\bar{\rho}$.
\end{definition}

We note that in the affine case, the above notion of lifting to characteristic zero agrees with lifting to $G(\mathcal{O}_L)$ for some $\ell$-adic number field $L$.

\begin{proposition}
If $G$ is a smooth affine group scheme over $\mathbb{Z}$ and $\Gamma$ is a profinite group, then any characteristic zero (continuous) lift of a residual representation \[ \bar{\rho} : \Gamma \to G(\bar{\mathbb{F}}_\ell) \] valued in $G(\bar{\mathbb{Z}}_\ell)$ factors through $G(\mathcal{O}_L) \hookrightarrow G(\bar{\mathbb{Z}}_\ell)$ for some $\ell$-adic number field $L$.
\end{proposition}

\begin{proof}
One can adapt the proof of the $GL_n$ case due to W. Sinnott as appears in Keith Conrad's blurb with minimal changes {\cite[Theorem 1]{keithBlurbCompactSubgroups}}.
\end{proof}

\begin{proposition}\label{propositionLiftingCounterexample}
There exists a profinite group $\Gamma$ such that given a positive integer $n \geq 2$, for all but finitely many primes $\ell$, then there exists a continuous representation \[ \bar{\rho} : \Gamma \to GL_n(\mathbb{F}_\ell) \] that does not lift to characteristic zero.
\end{proposition}

\begin{proof}
Let \[\Gamma = \prod_{n,\ell} GL_n(\mathbb{F}_\ell),\] and let $n \geq 2$. As a consequence of Jordan's theorem, the proof of {\cite[Corollary 9.2.2]{MR4717077}} shows that for $\ell \gg_n 0$, $GL_n(\mathbb{F}_\ell)$ is not a subgroup of $GL_n(\bar{\mathbb{Q}}_\ell)$. Thus, for such $\ell$, the canonical projection \[\pi_{n,\ell} : \Gamma \to GL_n(\mathbb{F}_\ell)\] cannot lift to characteristic zero.
\end{proof}

\subsection{Lifting and deformation functors}\label{subsectionLiftingFunctors}

Let $k$ be a finite field, and let $\mathcal{O}$ be the ring of integers of an $\ell$-adic number field with residue field $k$. We write $\mathcal{C}_{\mathcal{O}}$ for the category of complete local Noetherian $\mathcal{O}$-algebras with residue field $k$.

Let $\Gamma$ be a profinite group, let $G$ be a smooth group scheme over $\mathbb{Z}$, and let \[ \bar{\rho} : \Gamma \to G(k) \] be a residual representation. If $A \in \mathcal{C}_{\mathcal{O}}$, we say a continuous representation \[\rho : \Gamma \to G(A)\] is a lift of $\bar{\rho}$ if $\bar{\rho} = G(A \to k) \circ \rho$ for the natural map $A \to k$. We denote the set of lifts with values in $G(A)$ by $\mathrm{Lift}_{\bar{\rho}}(A)$. This defines a functor \[ \mathrm{Lift}_{\bar{\rho}} : \mathcal{C}_{\mathcal{O}} \to \mathrm{Set} \] where for a morphism $f : B \to A$, the map \[ \mathrm{Lift}_{\bar{\rho}}(f) : \mathrm{Lift}_{\bar{\rho}}(B) \to \mathrm{Lift}_{\bar{\rho}}(A) \] is given by $\rho_B \mapsto G(f) \circ \rho_B$. This is well-defined because $f$ is a local homomorphism.

We write $\widehat{G}(A) = \ker(G(A) \to G(k))$. We say that two lifts $\rho, \rho' \in \mathrm{Lift}_{\bar{\rho}}(A)$ are strictly equivalent if there exists $M \in \widehat{G}(A)$ such that $\rho' = M \rho M^{-1}$. The equivalence class of a lift $\rho$ of $\bar{\rho}$ is called the deformation class of $\rho$, and we write $\mathrm{Def}_{\bar{\rho}}(A)$ for the set of deformation classes of lifts in $\mathrm{Lift}_{\bar{\rho}}(A)$.

\begin{lemma}\label{lemmaUniqueDeformation}
Let $N$ be a profinite group which is prime to $\ell$, let $k$ be a finite field of characteristic $\ell$, and let \[  \bar{\rho} : N \to GL_n(k) \] be a residual representation. Then, for every $A \in \mathcal{C}_{\mathcal{O}}$, there exists a unique deformation class of lifts in $\mathrm{Def}_{\bar{\rho}}(A)$.
\end{lemma}

\begin{proof}
Since $N$ is prime to $\ell$, $N$ satisfies Mazur's $\Phi_\ell$ finiteness condition. The versal deformation ring $R_{\bar{\rho}}$ has a presentation \[ R_{\bar{\rho}} \cong \mathcal{O}[[ x_1, \ldots, x_s ]]/(f_1, \ldots, f_r) \] where $s = \dim_k H^1(N, \mathrm{ad}(\bar{\rho}))$ and $r = \dim_k H^2(N, \mathrm{ad}(\bar{\rho}))$ {\cite[Theorem 2.2(d)]{Böckle_2007}}.

An application of restriction-corestriction shows that \[H^i(N,\mathrm{ad}(\bar{\rho})) = (0)\] for $i > 0$, thus we find that $R_{\bar{\rho}} \cong \mathcal{O}$ and there is a unique deformation class of lifts for each $A \in \mathcal{C}_{\mathcal{O}}$.
\end{proof}

\begin{definition}
Let $\Gamma$ be a profinite group with a closed normal subgroup $N$ such that $N$ is prime to $\ell$. Recall that $k$ is a finite field of characteristic $\ell$ and that $\mathcal{O}$ is the ring of integers of an $\ell$-adic number field with residue field $k$. If \[\bar{\rho} : \Gamma \to G(k) \] is a residual representation and $\rho_N : N \to G(\mathcal{O})$ is a lift of $\bar{\rho}|_N$, then, for $A \in \mathcal{C}_{\mathcal{O}}$, we write \[ \mathrm{Lift}_{\bar{\rho}}^{\rho_N}(A) \subseteq \mathrm{Lift}_{\bar{\rho}}(A) \] for the subset of lifts $\rho \in \mathrm{Lift}_{\bar{\rho}}(A)$ satisfying $\rho|_N = \rho_N \otimes_{\mathcal{O}} A$. This defines a subfunctor \[ \mathrm{Lift}_{\bar{\rho}}^{\rho_N} : \mathcal{C}_{\mathcal{O}} \to \mathrm{Set}.\]
\end{definition}

\begin{lemma}\label{lemmaConjugationFunctor}
Let $N$ be a profinite group which is prime to $\ell$, let $(\mathcal{O},k)$ be as before with $k$ a finite field of characteristic $\ell$, let \[ \bar{\rho} : N \to GL_n(k) \] be a residual representation, and let $\rho_N : N \to GL_n(\mathcal{O})$ be a lift of $\bar{\rho}$. Then, there exists a functor \[ M : \mathrm{Lift}_{\bar{\rho}} \to \widehat{GL}_n \] such that if we write $M_{\rho}$ for the image of $\rho \in \mathrm{Lift}_{\bar{\rho}}(A)$ under \[M_A : \mathrm{Lift}_{\bar{\rho}}(A) \to \widehat{GL}_n(A),\] then \[M_{\rho} \, \rho \, M_{\rho}^{-1} = \rho_N \otimes_{\mathcal{O}} A.\]
\end{lemma}

\begin{proof}
The functor $\mathrm{Lift}_{\bar{\rho}}$ is representable by the lifting ring $R_{\bar{\rho}}^{\square} \in \mathcal{C}_{\mathcal{O}}$. Indeed, the lifting ring has a presentation \[ R_{\bar{\rho}}^{\square} \cong \mathcal{O}[[x_1,\ldots,x_s]]/(f_1,\ldots, f_r)\] where $s = \dim_k Z^1(N,\mathrm{ad}(\bar{\rho}))$ and $r = \dim_k H^2(N,\mathrm{ad}(\bar{\rho}))$ {\cite[Lemma 3.13]{MR4573253}}. Since $N$ is prime to $\ell$, we have $r = 0$, and so $R_{\bar{\rho}}^{\square}$ is a power series ring over $\mathcal{O}$. Hence, $R_{\bar{\rho}}^{\square} \in \mathcal{C}_{\mathcal{O}}$.

Let \[\rho^{\square} \in \mathrm{Lift}_{\bar{\rho}}(R_{\bar{\rho}}^{\square})\] be the universal lift. By Lemma~\ref{lemmaUniqueDeformation}, there exists $M^{\square} \in \widehat{GL}_n(R_{\bar{\rho}}^{\square})$ such that \[M^{\square} \rho^{\square} {(M^{\square})}^{-1} = \rho_N \otimes_{\mathcal{O}} A.\] If $\rho \in \mathrm{Lift}_{\bar{\rho}}(A)$, then there is a morphism $f_{\rho} : R_{\bar{\rho}}^{\square} \to A$ such that \[\rho = GL_n(f_{\rho}) \circ \rho^{\square}.\] Let $M_\rho = GL_n(f_\rho)(M^{\square})$. Then, by applying $GL_n(f_\rho)$ to the equation defining $M^{\square}$, we see that $M_\rho$ is as desired.
\end{proof}

\begin{proposition}\label{liftingFunctorDecomposition}
Let $\Gamma$ be a profinite group with a closed and normal subgroup $N$ such that $N$ is prime to $\ell$. Let $(\mathcal{O},k)$ be as before, with $k$ a finite field of characteristic $\ell$, let \[ \bar{\rho} : \Gamma \to GL_n(k) \] be a residual representation, and let \[\rho_N : N \to GL_n(\mathcal{O})\] be a lift of $\bar{\rho}|_N$. Then, we have an isomorphism of functors \[ \mathrm{Lift}_{\bar{\rho}} \simeq \mathrm{Lift}_{\bar{\rho}|_N} \times \mathrm{Lift}_{\bar{\rho}}^{\rho_N}.\]
\end{proposition}

\begin{proof}
Let $M : \mathrm{Lift}_{\bar{\rho}} \to \widehat{GL}_n$ be as in Lemma~\ref{lemmaConjugationFunctor}. Let \[\varphi : \mathrm{Lift}_{\bar{\rho}} \to \mathrm{Lift}_{\bar{\rho}|_N} \times \mathrm{Lift}_{\bar{\rho}}^{\rho_N}\] be defined by $\varphi_A(\rho) = (\rho|_N, M_{\rho|_N} \, \rho \, M_{\rho|_N}^{-1})$. We have an inverse map \[ \psi : \mathrm{Lift}_{\bar{\rho}|_N} \times \mathrm{Lift}_{\bar{\rho}}^{\rho_N} \to \mathrm{Lift}_{\bar{\rho}} \] defined by $\psi_A(\rho_0, \rho_1) = M_{\rho_0}^{-1}\, \rho_1 \, M_{\rho_0}$.
\end{proof}

\section{Representations of finitely generated groups}

Let $G$ be a smooth quasi-compact and separated group scheme over $\mathbb{Z}$, and let $\Gamma$ be a finitely generated group. The group scheme $G$ comes equipped with maps $e : \mathrm{Spec}(\mathbb{Z}) \to G$, $m : G \times G \to G$, and $i : G \to G$ satisfying the usual group diagrams. We state our results over $\mathbb{Z}$ for notational convenience. For example, the proofs should work more or less the same way over $\mathbb{Z}[1/M]$ for some $M \neq 0$.

We assume that we have at least one of the following finiteness conditions:
\begin{itemize}
\item $G$ is affine
\item $\Gamma$ is finitely presented.
\end{itemize}
These assumptions are meant to avoid issues about the existence of infinite products of schemes. The first assumption lets us use that infinite products of affine schemes exist. The second assumption allows us to use a finite product instead.

Consider the functor \[\mathrm{Hom}(\Gamma,G) : \mathrm{CRing} \to \mathrm{Set}\] given by $A \mapsto \mathrm{Hom}(\Gamma, G(A))$.

\begin{lemma}
There exists a unique (up to isomorphism) scheme $X$ that represents the functor $\mathrm{Hom}(\Gamma, G)$ in the sense that \[ X(A) \simeq \mathrm{Hom}(\Gamma, G(A)). \]
\end{lemma}

\begin{proof}
Let $x_1, x_2, \ldots, x_r \in \Gamma$ be generators of $\Gamma$, and let $F_r$ be the free group on $r$ letters.  For each $w \in F_r$, we have the corresponding word map $\tilde{w} : G^r \to G$.

We first assume $G$ is affine.
Let $I \subseteq F_r$ be the set of relations \[ I = \{w \in F_r \mid w(x_1,x_2,\ldots, x_r) = 1 \}. \] Since $G$ is affine, the product $\prod_{w \in I} G$ exists, and we can consider the fiber product
\[
\begin{tikzcd}
    X \arrow[r] \arrow[d] \arrow[dr, phantom, "\lrcorner", very near start]
      & G^r \arrow[d, "\prod_{w \in I} \tilde{w}"] \\
    \mathrm{Spec}(\mathbb{Z}) \arrow[r, "\prod_{w \in I} e"'] & \prod_{w \in I} G
\end{tikzcd}
\]
where the bottom map is the product of the group identity map $e : \mathrm{Spec}(\mathbb{Z}) \to G$ and the right map is the product of the word maps over the set of relations.

We now assume that $\Gamma$ is finitely presented, and we let $I$ be a finite set of relations such that the kernel of the map $F_r \to \Gamma$ is normally generated by $I$. We construct $X$ the same as before.

An element $f \in X(A)$ is a map $f : \mathrm{Spec}(A) \to X$. By the definition of the fiber product, we see that $f$ corresponds to a tuple $(g_1, g_2, \ldots g_r) \in G{(A)}^r$ such that $w(g_1,g_2,\ldots, g_r) = 1$ for all $w \in I$. This describes a homomorphism $\phi : \Gamma \to G(A)$ given by $x_i \mapsto g_i$, and conversely such a $\phi$ yields such a tuple $(g_1, g_2, \ldots, g_r) \in G{(A)}^r$, where $g_i = \phi(x_i)$, which in turn determines a map $f \in X(A)$.

The uniqueness is a standard lemma that schemes are determined by their functor of points on commutative rings.
\end{proof}

\begin{lemma}\label{lemmaHomSchemeFiniteType}
The scheme $X$ is of finite type over $\mathbb{Z}$; in particular, it has Noetherian local rings and the local rings at closed points have finite residue fields.
\end{lemma}

\begin{proof}
Since $G$ is smooth over $\mathbb{Z}$, it is also locally of finite type over $\mathbb{Z}$. Since $G$ is quasi-compact, it is of finite type. Hence, $G^r$ is of finite type over $\mathbb{Z}$. Since $\mathrm{Spec}(\mathbb{Z})$ is also of finite type over $\mathbb{Z}$, it follows that $X$ is of finite type. Schemes which are of finite type over $\mathbb{Z}$ have Noetherian local rings and the closed points of such schemes have finite residue fields.
\end{proof}

\begin{lemma}\label{lemmaHomSchemeLocalRings}
Let $\ell$ be a prime. Then, any map $f : \mathrm{Spec}(\bar{\mathbb{F}}_\ell) \to X$ factors through $\mathrm{Spec}(\bar{\mathbb{F}}_\ell) \to \mathrm{Spec}(k)$ for some $k \subseteq \bar{\mathbb{F}}_\ell$ finite. The unique point $x \in X$ in the image of $f$ is a closed point, and the local ring $\mathcal{O}_{X,x}$ is a Noetherian local ring with finite residue field.
\end{lemma}

\begin{proof}
A morphism $f : \mathrm{Spec}(\bar{\mathbb{F}}_{\ell}) \to X$ corresponds to a point $x \in X$ and a local homomorphism $\mathcal{O}_{X,x} \to \bar{\mathbb{F}}_\ell$. The local ring $\mathcal{O}_{X,x}$ is the localization of a commutative ring of finite type over $\mathbb{Z}$ since $X$ is locally of finite type over $\mathbb{Z}$. Hence, the image of $\mathcal{O}_{X,x} \to \bar{\mathbb{F}}_{\ell}$ is a finitely generated, and hence finite, subfield $k \subseteq \bar{\mathbb{F}}_\ell$. Then, $\mathrm{Spec}(\bar{\mathbb{F}}_\ell) \to X$ factors through $\mathrm{Spec}(\bar{\mathbb{F}}_\ell) \to \mathrm{Spec}(k)$. It follows that $x$ is a closed point of $X$.
\end{proof}

\begin{theorem}\label{liftingFinitelyGenerated}
Let $\Gamma$ be a finitely generated group, and let $G$ be a smooth quasi-compact and separated group scheme over $\mathbb{Z}$.
Assume that either $\Gamma$ is finitely presented or $G$ is affine.
Then, there exists a constant $N = N(\Gamma, G)$ depending on $\Gamma$ and $G$ such that for all primes $\ell$ not dividing $N$, every residual representation \[ \bar{\rho} : \Gamma \to G(\bar{\mathbb{F}}_\ell) \] lifts to characteristic zero.
\end{theorem}

\begin{proof}
By Lemma~\ref{lemmaHomSchemeFiniteType}, the map \[ X \to \mathrm{Spec}(\mathbb{Z})\] is of finite type. Thus, by Generic Flatness~\cite[{Tag 052A}]{stacks-project}, there exists an integer $N$ such that \[ X[1/N] \to \mathrm{Spec}(\mathbb{Z}[1/N]) \] is flat.

Let $\ell$ be a prime not dividing $N$, and let $\bar{\rho} : \Gamma \to G(\bar{\mathbb{F}}_\ell)$ be a homomorphism. This corresponds to a map $\varphi : \mathrm{Spec}(\bar{\mathbb{F}}_\ell) \to X$. Since $N$ is invertible in $\bar{\mathbb{F}}_\ell$, this map factors through the open subscheme $X[1/N] \to X$. If $x \in X$ is the corresponding closed point, then the local ring $\mathcal{O}_{X,x}$ is flat over $\mathbb{Z}[1/N]$. Over a PID, a module is flat if and only if it is torsion free. Thus, $\mathcal{O}_{X,x}$ has no $\mathbb{Z}[1/N]$-torsion. By Lemma~\ref{lemmaHomSchemeLocalRings}, the local ring $\mathcal{O}_{X,x}$ is Noetherian. Thus, the completion $\widehat{\mathcal{O}}_{X,x}$ is flat over $\mathcal{O}_{X,x}$ {\cite[{Tag 00MB}]{stacks-project}}. Hence, $\widehat{\mathcal{O}}_{X,x}$ is flat over $\mathbb{Z}[1/N]$. The completion $\widehat{\mathcal{O}}_{X,x}$ is also a $\mathbb{Z}_\ell$-algebra. It has no $\mathbb{Z}_\ell$-torsion because every ideal of $\mathbb{Z}_\ell$ is generated by an integer and no element of $\widehat{\mathcal{O}}_{X,x}$ is annihilated by a nonzero integer. Hence, $\widehat{\mathcal{O}}_{X,x}$ is a flat $\mathbb{Z}_\ell$-algebra.

By the proof of {\cite[Proposition 2.2(i)]{MR2551764}}, there exists a quotient $\mathcal{O}$ of $\widehat{\mathcal{O}}_{X,x}$ which is an integral domain whose normalization is the ring of integers $\mathcal{O}_L$ of a finite extension $L$ of $\mathbb{Q}_\ell$.  By the Going-Up Theorem, the map $\widehat{\mathcal{O}}_{X,x} \to \mathcal{O} \to \mathcal{O}_L$ is a local homomorphism. Hence, we have a commutative diagram 
\[
\begin{tikzcd}
    \mathcal{O}_{X,x} \arrow[r] \arrow[d] & \mathcal{O}_L \arrow[d] \\
    \mathcal{O}_{X,x}/\mathfrak{m}_x \arrow[r] & \mathcal{O}_L/\mathfrak{m}_L
\end{tikzcd}
\]
There exists an inclusion of the finite field $\mathcal{O}_L/\mathfrak{m}_L$ into $\bar{\mathbb{F}}_\ell$ such that the composition \[\mathcal{O}_{X,x} \to \mathcal{O}_L/\mathfrak{m}_L \to \bar{\mathbb{F}}_\ell\] yields the map corresponding to $\varphi : \mathrm{Spec}(\bar{\mathbb{F}}_\ell) \to X$. View $\bar{\rho}$ as a representation with values defined over $\mathcal{O}_L/\mathfrak{m}_L \subseteq \bar{\mathbb{F}}_\ell$. The map $\mathcal{O}_{X,x} \to \mathcal{O}_L$ corresponds to a representation \[\rho : \Gamma \to G(\mathcal{O}_L)\] which is a lift of $\bar{\rho}$ along the quotient map $\mathcal{O}_L \to \mathcal{O}_L/\mathfrak{m}_L$.
\end{proof}

\begin{lemma}\label{lemmaGAProfinite}
Let $G$ be a smooth quasi-compact and separated group scheme over $\mathbb{Z}$, and let $A \in \mathcal{C}_{\mathcal{O}}$. Then, $G(A)$ is a profinite group, and the natural projections $G(A) \to G(A/\mathfrak{m}_A^n)$ are surjective.
\end{lemma}

\begin{proof}
By~\cite[Proposition 3.1]{MR2985010}, for each $n$, we have that $G(A/\mathfrak{m}_A^n)$ is Hausdorff. Since $G$ is of finite type, we have that $G(A/\mathfrak{m}_A^n)$ is finite. The canonical map $G(A) \to G(A/\mathfrak{m}_A^n)$ is continuous, and since $G$ is smooth, it is also surjective. Consider the map \[G(A) \to \varprojlim G(A/\mathfrak{m}_A^n).\] Since $G$ quasi-compact, $G(A)$ is the finite union of $U_i(A)$ for smooth affine opens $U_i \subseteq G$. Each $U_i(A)$ is closed subspace of $A^{n_i}$ for some $n_i$. In particular, $G(A)$ is quasi-compact. It follows by completeness of $A$ that $G(A) \to \varprojlim G(A/\mathfrak{m}_A^n)$ is bijective. Thus, $G(A) \to \varprojlim G(A/\mathfrak{m}_A^n)$ is a continuous bijection from a quasi-compact space to a Hausdorff space. Hence, the map is a homeomorphism, and $G(A)$ is profinite.
\end{proof}

\begin{corollary}\label{corollaryLiftingGeometric}
Let $X$ be a connected variety over an algebraically closed field of characteristic $0$, and let $G$ be a smooth quasi-compact and separated group scheme over $\mathbb{Z}$. Then, there exists a constant $N = N(X,G)$ depending on $X$ and $G$ such that for all primes $\ell$ not dividing $N$, every representation \[ \bar{\rho} : \pi_1(X) \to G(\bar{\mathbb{F}}_\ell) \] lifts to characteristic zero.
\end{corollary}

\begin{proof}
As explained in the introduction of the paper~\cite{MR4703673}, the \'etale fundamental group $\pi_1(X)$ is the profinite completion of a finitely presented discrete group. The result now follows by Theorem~\ref{liftingFinitelyGenerated} and Lemma~\ref{lemmaGAProfinite}.
\end{proof}

\begin{corollary}
Let $n \geq 3$ and $m \geq 1$ be a positive integers. Then, there exists a constant $N = N(m,n)$ such that if $p$ is a prime and $\ell \geq N$ is prime, then every representation \[ \bar{\rho} : SL_n(\mathbb{Z}_p) \to GL_m(\bar{\mathbb{F}}_\ell) \] lifts to characteristic zero.
\end{corollary}

\begin{proof}
Let $\Gamma = SL_n(\mathbb{Z})$. Then, $\Gamma$ is a finitely generated group {\cite[Corollary 4.3(a)]{MR244257}}. By Theorem~\ref{liftingFinitelyGenerated}, there exists a constant $N = N(\Gamma, GL_m)$ such that if $\ell$ does not divide $N$, then every residual representation \[ \bar{\rho} : SL_n(\mathbb{Z}) \to GL_m(\bar{\mathbb{F}}_\ell) \] lifts to characeristic zero. Recall that $SL_n(\mathbb{Z})$ satisfies the congruence subgroup property for $n \geq 3$ {\cite{MennickeFiniteFactorGroups,MR244257}}. Thus, the profinite completion of $SL_n(\mathbb{Z})$ is isomorphic to $\prod_{p} SL_n(\mathbb{Z}_p)$.

Let $\bar{\rho} : SL_n(\mathbb{Z}_p) \to GL_m(\bar{\mathbb{F}}_\ell)$ be a residual representation with $\ell$ not dividing $N$. Then, $\bar{\rho}$ has finite image. Thus, it has values in $GL_m(k)$ for some finite field $k$. We then have a representation \[ SL_n(\mathbb{Z}) \to \prod_{p'} SL_n(\mathbb{Z}_{p'}) \to SL_n(\mathbb{Z}_p) \to GL_m(k).\] This representation lifts to characteristic zero, so there is a lift \[ SL_n(\mathbb{Z}) \to GL_m(\mathcal{O}).\] Since $GL_m(\mathcal{O})$ is profinite, this representation factors through a unique representation \[ \prod_{p'} SL_n(\mathbb{Z}_{p'}) \to GL_m(\mathcal{O}). \] Hence, we obtain a continuous lift \[ SL_n(\mathbb{Z}_p) \to \prod_{p'} SL_n(\mathbb{Z}_{p'}) \to GL_m(\mathcal{O}).\]
\end{proof}

\section{Clifford Theory}\label{sectionCliffordTheory}

In this section, we extend the Clifford theory developed in the papers of Clozel-Harris-Taylor and Choi {\cite{MR2470687,MR3622123}} to decompose lifting functors for residual representations of Godeaux-Serre varieties for residual characteristics coprime to the order of the geometric fundamental group. We are also grateful for the original approach of Clifford {\cite{MR1503352}}.

The structure of this section is centered around three propositions: Proposition~\ref{propositionDisjointDecomposition}, Proposition~\ref{propositionUniqueOrbitIsotypic}, and Proposition~\ref{propositionExtendableGaloisReduction}. Each of these propositions successively decomposes the lifting functor $\mathrm{Lift}_{\bar{\rho}}^{\rho_N}$ under suitable assumptions, and then we apply these to obtain the desired Galois reduction theorem for Godeaux-Serre varieties in Theorem~\ref{GodeauxSerreLiftingDecomposition}.

Let $\Gamma$ be a profinite group with a closed normal subgroup $N \subseteq \Gamma$. We assume throughout this section that all residual representations \[ \bar{\rho} : \Gamma \to GL_n(\bar{\mathbb{F}}_\ell) \] have residual characteristic $\ell$ coprime to the pro-order of $N$. If $\tau : N \to GL_n(A)$ is a representation of $N$, then we have an action $(\gamma.\tau)(n) = \tau(\gamma^{-1}n\gamma)$. We write $\Gamma_{\tau}$ for the stabilizer of the isomorphism class of $\tau$, i.e., we have \[ \Gamma_{\tau} = \{ \gamma \in \Gamma \mid \gamma.\tau \sim \tau \}. \] If $\gamma \in N$, then $\tau(\gamma^{-1}n\gamma) = {\tau(\gamma)}^{-1}\tau(n)\tau(\gamma)$. Thus, $N \subseteq \Gamma_{\tau}$.

Recall that for a residual representation \[ \bar{\rho} : \Gamma \to GL_m(k) \] and a chosen lift \[ \rho_N : N \to GL_m(\mathcal{O}),\] we defined the subfunctor $\mathrm{Lift}_{\bar{\rho}}^{\rho_N}$ of $\mathrm{Lift}_{\bar{\rho}} : \mathcal{C}_{\mathcal{O}} \to \mathrm{Set}$ by \[ \mathrm{Lift}_{\bar{\rho}}^{\rho_N}(A) = \{ \rho \in \mathrm{Lift}_{\bar{\rho}}(A) \mid \rho|_N = \rho_N \otimes_{\mathcal{O}} A \}. \] In this section, we also use a module-theoretic version of this. If $V$ is a free $\mathcal{O}$-module of finite rank, a residual representation is a continuous homomorphism \[ \bar{\rho} : \Gamma \to GL(V_k) \] where $V_k = V \otimes_{\mathcal{O}} k$. A lift of $\bar{\rho}$ over $A \in \mathcal{C}_{\mathcal{O}}$ is a continuous homomorphism \[\rho : \Gamma \to GL(V_A)\] lifting $\bar{\rho}$ along $GL(V_A) \to GL(V_k)$ where $V_A = V \otimes_{\mathcal{O}} A$ where $GL(V_A)$ is given the profinite topology coming from $A \simeq \varprojlim A/\mathfrak{m}_A^{n}$. A homomorphism \[\rho : \Gamma \to GL(V_A)\] is continuous if and only if for all $n \geq 1$, the reduction $\rho_n : \Gamma \to GL(V_{A/\mathfrak{m}_A^{n}})$ has open kernel. A choice of basis ${(e_i)}_{i=1}^{d}$ of $V$ specifies isomorphisms \[ GL_d(A) \xrightarrow{\sim} GL(V_A) \] given by \[ {(a_{j,i})}_{1 \leq i,j \leq d} \mapsto \left( e_i \mapsto \sum_{j} a_{j,i}e_j \right). \] This lets us translate between the two notions, so we use the same notation for both.

\begin{lemma}\label{lemmaIndependenceNRepresentation}
Let $\bar{\rho} : \Gamma \to GL(V_k)$ be a residual representation, and let \[\rho_N, \rho_N' : N \to GL(V)\] be two lifts of $\bar{\rho}|_N$ over $\mathcal{O}$. Then, there is an isomorphism \[ \mathrm{Lift}_{\bar{\rho}}^{\rho_N} \simeq \mathrm{Lift}_{\bar{\rho}}^{\rho_N'}.\]
\end{lemma}

\begin{proof}
Since $\ell$ is coprime to the pro-order of $N$, by Lemma~\ref{lemmaUniqueDeformation} there exists a matrix \[ M \in \widehat{GL}(V) = \ker(GL(V) \to GL(V_k)) \] such that $\rho_N' = M\rho_N M^{-1}$. Let $\varphi_A : \mathrm{Lift}_{\bar{\rho}}^{\rho_N}(A) \to \mathrm{Lift}_{\bar{\rho}}^{\rho_N'}(A)$ be defined by \[\varphi_A(\rho) = M\rho M^{-1}.\] The inverse map is given by conjugating by the inverse of $M$.
\end{proof}

We will often use the above lemma implicitly when we want the chosen lift $\rho_N$ to respect a direct sum decomposition of the residual representation.

\begin{lemma}
Let $\bar{\rho} : \Gamma \to GL_m(\bar{\mathbb{F}}_\ell)$ be a residual representation. Recall that $\ell$ is coprime to the pro-order of $N$. Then, there exists a finite field $k \subseteq \bar{\mathbb{F}}_\ell$ such that $\bar{\rho}$ factors through the inclusion $\iota : GL_m(k) \hookrightarrow GL_m(\bar{\mathbb{F}}_\ell)$ as $\bar{\rho} = \iota \circ \bar{\rho}_k$ and such that $\bar{\rho}_k : \Gamma \to GL_m(k)$ is such that $\bar{\rho}_k|_N$ is isomorphic to the direct sum of absolutely irreducible $N$-representations.
\end{lemma}

\begin{proof}
This is a consequence of Maschke's theorem by using that the image of any continuous $N$-representation valued in $GL_m(\bar{\mathbb{F}}_\ell)$ will be finite. The conjugating matrices to realize the isomorphism are also defined over a finite field.
\end{proof}

\begin{definition}\label{defNAbsolutelySemisimple}
We say that a residual representation \[ \bar{\rho} : \Gamma \to GL(V_k) \] is $N$-absolutely semisimple if there is a decomposition \[V = \bigoplus_{i = 1}^{t} W_i\] of free $\mathcal{O}$-modules of finite rank such that each ${(W_i)}_k \subseteq V_k$ is an $N$-stable subrepresentation of $\bar{\rho}|_N$ which is absolutely irreducible.
\end{definition}

\begin{lemma}\label{lemmaAbsolutelySemiSimple}
Let $\bar{\rho} : \Gamma \to GL(V_k)$ be $N$-absolutely semisimple, and let \[V = \bigoplus_{i = 1}^{t} W_i\] be a decomposition of $V$ into a direct sum of free $\mathcal{O}$-modules of finite rank such that each ${(W_i)}_k \subseteq V_k$ is an $N$-stable subrepresentation of $\bar{\rho}|_N$ which is absolutely irreducible. Let \[\bar{\tau}_i : N \to GL({(W_i)}_k)\] be the restriction of the action of $\bar{\rho}|_N$ onto the subrepresentation ${(W_i)}_k$, and let \[\tau_i : N \to GL(W_i)\] be a lift of $\bar{\tau}_i$ over $\mathcal{O}$. For any $g \in \Gamma$ and any $\rho \in \mathrm{Lift}_{\bar{\rho}}(A)$, there exist unique $A$-linear maps \[a_{j,i}(g) : {(W_i)}_A \to {(W_j)}_A\] such that \[\rho(g) = \sum_{1 \leq i,j \leq t} a_{j,i}(g).\]Let $\rho_N = \bigoplus_{i = 1}^{t} \tau_i$. If $\rho \in \mathrm{Lift}_{\bar{\rho}}^{\rho_N}(A)$, then \[a_{j,i}(g) \in \mathrm{Hom}_N(\tau_i \otimes A, (g^{-1}\tau_j) \otimes A).\] In particular, $a_{j,i}(g) = 0$ for all $i$ and $j$ such that $\bar{\tau}_i$ is not isomorphic to $g^{-1}.\bar{\tau}_j$.
\end{lemma}

\begin{proof}
The existence and uniqueness of the $a_{j,i}(g)$ follows from the properties of free modules.

Now, suppose $\rho \in \mathrm{Lift}_{\bar{\rho}}^{\rho_N}$. For any $n \in N$, we have that \[\rho(n) = \sum_{i = 1}^{t} (\tau_i \otimes A)(n) : {(W_i)}_A \to {(W_i)}_A.\] Thus, by uniqueness, we find that $a_{i,i}(n) = (\tau_i \otimes A)(n)$ and $a_{j,i}(n) = 0$ if $i \neq j$. Consider the equation \[\rho(g)\rho(n) = \rho(gng^{-1})\rho(n).\] Upon expanding, we find that \[ \sum_{1 \leq i,j \leq t} a_{j,i}(g) \circ (\tau_i\otimes A)(n) = \sum_{1 \leq i,j \leq t} (\tau_j \otimes A)(gng^{-1}) \circ a_{j,i}(g).\] Hence, for all $i,j$, we have that \[ a_{j,i}(g) \circ (\tau_i \otimes A)(n) = (\tau_j \otimes A)(gng^{-1}) \circ a_{j,i}(g).\] Thus, $a_{j,i}(g) \in \mathrm{Hom}_N(\tau_i \otimes A, (g^{-1}\tau_j) \otimes A)$. If $\bar{\tau}_i$ and $g^{-1}\bar{\tau}_j$ are not isomorphic, then, by {\cite[Lemma 6.3]{MR3875451}}, we find that $a_{j,i}(g) = 0$.
\end{proof}

\begin{proposition}\label{propositionDisjointDecomposition}
Let $\bar{\rho} : \Gamma \to GL(V_k)$ be a residual representation, and suppose $V = V_1 \oplus V_2$ where ${(V_1)}_k$ and ${(V_2)}_k$ are $\Gamma$-stable subrepresentations such that each ${(V_i)}_k$ is $N$-absolutely semisimple and such that $\mathrm{Hom}_N({(V_1)}_k,{(V_2)}_k) = 0$. Let \[\bar{\rho}_i : \Gamma \to GL({(V_i)}_k)\] be the restriction of the action of $\bar{\rho}$ to the subrepresentation ${(V_i)}_k$, let $\rho_{i,N}$ be a lift of $\bar{\rho}_i|_N$ over $\mathcal{O}$, and let $\rho_N = \rho_{1,N} \oplus \rho_{2,N}$. Then, we have an isomorphism of functors \[ \mathrm{Lift}_{\bar{\rho}}^{\rho_N} \simeq \mathrm{Lift}_{\bar{\rho}_1}^{\rho_{1,N}} \times \mathrm{Lift}_{\bar{\rho}_2}^{\rho_{2,N}}.\]
\end{proposition}

\begin{proof}
By Lemma~\ref{lemmaIndependenceNRepresentation}, we may assume that each $\rho_{i,N}$ respects the $N$-absolutely semisimple decomposition. Then, write $\rho \in \mathrm{Lift}_{\bar{\rho}}^{\rho_N}(A)$ as $\rho(g) = \sum_{i,j} a_{j,i}(g)$ as in Lemma~\ref{lemmaAbsolutelySemiSimple}. Since each ${(V_i)}_k$ is $\Gamma$-stable, the absolutely irreducible representations appearing in ${(V_1)}_k$ are disjoint from those appearing in ${(V_2)}_k$. It follows that each ${(V_i)}_A$ is $\Gamma$-stable under the action of $\rho$ on $V_A$. Let \[\rho_i : \Gamma \to GL({(V_i)}_A)\] be the restriction of the action of $\rho$ on $V_A$ to ${(V_i)}_A$. The desired map is then $\rho \mapsto (\rho_1,\rho_2)$. The inverse map is given by $(\rho_1,\rho_2) \mapsto \rho_1 \oplus \rho_2$.
\end{proof}

\begin{definition}\label{definitionNIsotypic}
Let $\bar{\rho} : \Gamma \to GL(V_k)$ be a residual representation which is $N$-absolutely semisimple. Write $V = \bigoplus_{i = 1}^{t} W_i$ as in Definition~\ref{defNAbsolutelySemisimple}. Let \[\bar{\tau} : N \to GL(V_k)\] be an absolutely irreducible representation. Let $I_{\bar{\tau}}$ be the set of indices \[i \in \{ 1, 2, \ldots, t \}\] such that ${(W_i)}_k$ is isomorphic to $\bar{\tau}$ as $N$-representations. We set \[V_{\bar{\tau}} = \bigoplus_{i \in I_{\bar{\tau}}} W_i.\] Then, the reduction ${(V_{\bar{\tau}})}_k \subseteq V_k$ is independent of the choice of direct sum decomposition \[V = \bigoplus_{i = 1}^{t} W_i.\] We call ${(V_{\bar{\tau}})}_k$ the $N$-isotypic component of $V_k$ determined by $\bar{\tau}$. 
\end{definition}

\begin{proposition}\label{propositionUniqueOrbitIsotypic}
Let $\bar{\rho} : \Gamma \to GL(V_k)$ be a residual representation which is $N$-absolutely semisimple. Write $V = \bigoplus_{i = 1}^{t} W_i$ as in Definition~\ref{defNAbsolutelySemisimple} and let \[\bar{\tau}_i : N \to GL({(W_i)}_k)\] be the absolutely irreducible representations of $N$ given by restricting the action of $\bar{\rho}$ on ${(W_i)}_k$ to $N$. Assume that the action on the isomorphism classes of the ${\{ \bar{\tau}_i \}}_{i = 1}^{t}$ is transitive, i.e., for all $1 \leq i,j \leq t$, there exists $g \in \Gamma$ such that $g.\bar{\tau}_i \sim \bar{\tau}_j$.

Let $\bar{\tau}_0 : N \to GL(W_k)$ be an absolutely irreducible representation isomorphic to $\bar{\tau}_i$ for some $1 \leq i \leq t$. Let \[I_0 = \{ i \in \{1, \ldots, t\} \mid \bar{\tau}_i \sim \bar{\tau}_0 \},\] and let $V_0 = \bigoplus_{i \in I_0} W_i$. Then, ${(V_0)}_k$ is a $\Gamma_{\bar{\tau}_0}$-stable subrepresentation of $\bar{\rho}$. Let \[ \bar{\rho}_0 : \Gamma_{\bar{\tau}_0} \to GL({(V_0)}_k) \] be the representation formed by restricting the action of $\bar{\rho}$ on ${(V_0)}_k$ to $\Gamma_{\bar{\tau}_0}$. Then, for chosen lifts $\rho_N$ of $\bar{\rho}|_N$ and $\rho_{0,N}$ of $\bar{\rho}_{0,N}$, we have an isomorphism of functors \[ \mathrm{Lift}_{\bar{\rho}}^{\rho_N} \simeq \mathrm{Lift}_{\bar{\rho}_0}^{\rho_{0,N}} \times {\widehat{\mathrm{Cent}}(\rho_{0,N})}^{[\Gamma : \Gamma_{\bar{\tau}_0}] - 1}\] where $\widehat{\mathrm{Cent}}(\rho_{0,N})(A)$ consists of the elements of \[\widehat{GL}({(V_0)}_A) = \ker\left( GL({(V_0)}_A) \to GL({(V_0)}_k)\right)\] commuting with image of $\rho_{0,N} \otimes A$.
\end{proposition}

\begin{proof}
By Lemma~\ref{lemmaIndependenceNRepresentation}, we may assume that $\rho_N = \bigoplus_{i = 1}^{t} \tau_i$ for lifts \[\tau_i : N \to GL(W_i)\] of $\bar{\tau}_i$ and, similarly, that $\rho_{0,N} = \bigoplus_{i \in I} \tau_i$. Let $I_0, I_1, \ldots, I_{s}$ be a partition of $\{1, \ldots, t\}$ such that with \[V_j = \bigoplus_{i \in I_j} W_i\] we have that ${(V_j)}_k$ is an $N$-isotypic component of $V_k$. We have an action of $\Gamma$ on $\{0,1, \ldots, s \}$ such that $g.j = j'$ if and only if for all $i \in I_{j}$ and all $i' \in I_{j'}$, we have that $g.\bar{\tau}_i$ is isomorphic to $\bar{\tau}_{i'}$. Let $\rho_{j,N} = \bigoplus_{i \in I_j} \tau_i$.

Let $\rho \in \mathrm{Lift}_{\bar{\rho}}^{\rho_N}(A)$. We can write \[ \rho(g) = \sum_{0 \leq i,j \leq s} a_{j,i}(g) : {(V_i)}_A \to {(V_j)}_A.\] By Lemma~\ref{lemmaAbsolutelySemiSimple}, we have that \[\rho(g) = \sum_{i = 0}^{s} a_{g.i,i}(g) : {(V_i)}_A \to {(V_{g.i})}_A. \] For $g \in \Gamma_{\bar{\tau}_0}$, we have that \[a_{g.0,0}(g) : {(V_0)}_A \to {(V_0)}_A\] yields a $\Gamma_{\bar{\tau}_0}$-stable subrepresentation $\rho_0 : \Gamma_{\bar{\tau}_0} \to GL({(V_0)}_A)$. The map $\rho \mapsto \rho_0$ is how the isomorphism of functors is defined in the first component.

Let $\sigma_0, \sigma_1 \ldots, \sigma_d$ be a system of coset representatives for $\Gamma_{\bar{\tau}_0}$ in $\Gamma$; we assume that $\sigma_0$ is the identity element. For each $\sigma \in \{ \sigma_1,\ldots, \sigma_d\}$, choose an isomorphism \[ \phi_\sigma : V_0 \to V_{\sigma.0}\] between $\sigma.\rho_{0,N}$ and $\rho_{\sigma.0,N}$ lifting \[ \bar{a}_{\sigma.0,0} : {(V_0)}_k \to {(V_{\sigma.0})}_k.\] Thus, $\phi_\sigma$ should satisfy the equation \[ \rho_{\sigma.0,N}(n) \circ \phi_\sigma = \phi_\sigma \circ \rho_{0,N}(\sigma^{-1}n\sigma) \] for all $n \in N$. We let $\phi_0 = \mathrm{id}_{V_0}$. If $\phi_{\sigma}' : {(V_0)}_A \to {(V_{\sigma.0})}_A$ is another isomorphism satisfying the same equation and lifting $\bar{a}_{\sigma.0,0}$, then $\phi_{\sigma}' = \phi_\sigma \circ c_\sigma$ for a unique $c_{\sigma} \in \widehat{\mathrm{Cent}}(\rho_{0,N})(A)$ given by $c_\sigma = \phi_\sigma^{-1} \circ \phi_\sigma'$.

Note that the maps $a_{g.i,i}(g)$ satisfy the equations \[ \rho_{g.i,N}(n) \circ a_{g.i,i}(g) = a_{g.i,i}(g) \circ \rho_{i,N}(g^{-1}ng).\] Thus, the tuple ${(a_{\sigma_j.0,0}(\sigma_j))}_{j = 1}^{d}$ defines a tuple ${(c_{\sigma_j})}_{j = 1}^{d}$ given by $c_\sigma = \phi_\sigma^{-1} \circ a_{\sigma.0,0}(\sigma)$. The isomorphism of functors is given by $\rho \mapsto (\rho_0, (c_{\sigma_1},\ldots,c_{\sigma_d}))$.

We now describe the inverse map. Let \[(\rho_0, {(c_{\sigma_j})}_{j = 1}^{d}) \in \mathrm{Lift}_{\bar{\rho}_0}^{\rho_{0,N}}(A) \times {\widehat{\mathrm{Cent}}(\rho_{0,N})(A)}^{[\Gamma : \Gamma_{\bar{\tau}_0}] - 1}. \] There exists a unique $\Gamma_{\bar{\tau}_0}$-equivariant function \[ a_0 : \Gamma \to \coprod_{j = 0}^{s} \mathrm{Hom}_A({(V_0)}_A,{(V_j)}_A) \] satisfying $a_0(g) = \rho_0(g)$ for $g \in \Gamma_{\bar{\tau}_0}$ and $a_0(\sigma) = \phi_\sigma \circ c_\sigma$ for $\sigma \in \{ \sigma_1, \ldots, \sigma_d \}$. By $\Gamma_{\bar{\tau}_0}$-equivariance, we meant that for $g \in \Gamma$ and $h \in \Gamma_{\bar{\tau}_0}$, we have \[ a_0(gh) = a_0(g) \circ a_0(h).\] Moreover, for each $g \in \Gamma$, $a_0(g) : {(V_0)}_A \to {(V_{g.0})}_A$ is an isomorphism. We now define \[ a_j : \Gamma \to \coprod_{j' = 0}^{s} \mathrm{Hom}_A({(V_j)}_A,{(V_{j'})}_A) \] for $0 \leq j \leq s$. For $g, h \in \Gamma$, define $a_{h.0}(g) = a_0(gh) \circ {(a_0(h))}^{-1} : {(V_{h.0})}_A \to {(V_{gh.0})}_A$. This is well-defined because $a_0$ is $\Gamma_{\bar{\tau}_0}$-equivariant.

Now, let $\rho : \Gamma \to GL(V_A)$ be defined by $\rho(g) = \sum_{j = 0}^{s} a_i(g)$. We check that $\rho$ is a homomorphism. We have \[ \rho(g)\rho(h) = \sum_{j = 0}^{s} a_j(g) \sum_{j = 0}^{s} a_j(h) = \sum_{j = 0}^{s} a_{h.j}(g)a_j(h).\] For $j = \sigma.0$, we have that \[ a_{h.j}(g)a_j(h) = {(a_0(gh\sigma) \circ {(a_0(h\sigma))}^{-1})} \circ {(a_0(h\sigma) \circ {(a_0(\sigma))}^{-1})}. \] This simplifies to \[ a_0(gh\sigma) \circ {(a_0(\sigma))}^{-1} = a_{\sigma.0}(gh).\] Hence, $\rho$ is a homomorphism. By the definition, we see that $\rho$ is a lift of $\bar{\rho}$.
\end{proof}

\begin{proposition}\label{propositionExtendableGaloisReduction}
Assume that the short exact seqeuence \[ 1 \to N \to \Gamma \to \Gamma/N \to 1 \] is split, so that $\Gamma = N \rtimes \Gamma/N$. Let $\tau : N \to GL(W)$ be an absolutely irreducible representation of $N$ over $\mathcal{O}$ such that $\tau$ extends to $\Gamma$. Let $\bar{\rho} : \Gamma \to GL(V_k)$ be a residual representation such that $\bar{\rho}|_N$ is isomorphic to the direct sum of $m$ copies of the reduction of $\tau$. Then, there exists a residual representation $\bar{\gamma} : \Gamma/N \to GL_m(k)$ such that, for any lift $\rho_N$ of $\bar{\rho}|_N$ over $\mathcal{O}$, there is an isomorphism of functors \[ \mathrm{Lift}_{\bar{\rho}}^{\rho_N} \simeq \mathrm{Lift}_{\bar{\gamma}}.\]
\end{proposition}

\begin{proof}
By Lemma~\ref{lemmaIndependenceNRepresentation}, it suffices to prove this isomorphism for some lift $\rho_N$ of $\bar{\rho}|_N$. We'll choose $\rho_N$ to respect the direct sum as we describe below.

Let $V = \bigoplus_{i = 1}^{m} W_i$ where each $W_i$ is a free $\mathcal{O}$-submodule of finite rank such that ${(W_i)}_k$ is an $N$-stable subrepresentation of $\bar{\rho}|_N$ isomorphic to the reduction of the absolutely irreducible representation $\tau$. Then, there exists an $\mathcal{O}$-module isomorphism $b_i : W \xrightarrow{\sim} W_i$ such that its reduction $\bar{b}_i$ satisfies \[ \bar{b}_i \circ \bar{\tau}(n) = \bar{\rho}(n)|_{{(W_i)}_k} \circ \bar{b}_i. \] Define $\rho_N : N \to GL(V)$ by the equations \[ \rho_N(n)|_{W_i} = b_i \circ \tau(n) \circ b_i^{-1}.\] Then, $\rho_N$ is a homomorphism and the reduction $\rho_N$ is $\bar{\rho}$.

We denote the extension of $\tau$ to $\Gamma$ also by $\tau$. We now define functions \[b_{j,i} : \Gamma \to \mathrm{Hom}_{\mathcal{O}}(W_i, W_j)\] by the formula \[ b_{j,i}(g) = b_j \circ \tau(g) \circ b_{i}^{-1} \] for all $1 \leq i,j \leq m$. Observe that the functions $b_{j,i}$ satisfy the following properties:
\begin{itemize}
\item for all $1 \leq i,j \leq m$ and $g \in \Gamma$, $b_{j,i}(g) : W_i \to W_j$ is an isomorphism,
\item for all $1 \leq i,j \leq m$, $g \in \Gamma$, and $n \in N$, we have \[ b_{j,i}(g) \circ \rho_N(g^{-1}ng)|_{W_i} = \rho_N(n)|_{W_j} \circ b_{j,i}(g),\]
\item and for all $1 \leq i_1, i_2, i_3 \leq m$ and all $g, h \in \Gamma$, we have \[ b_{i_3,i_2}(g)b_{i_2,i_1}(h) = b_{i_3,i_1}(gh).\]
\end{itemize}
Each of these can be checked by using the defining formulas.

Let $\rho \in \mathrm{Lift}_{\bar{\rho}}^{\rho_N}(A)$. Then, for $g \in \Gamma$, we can write \[\rho(g) = \sum_{j,i} a_{j,i}(g) : {(W_i)}_A \to {(W_j)}_A\] as in Lemma~\ref{lemmaAbsolutelySemiSimple}. By Schur's Lemma, $a_{j,i}(g)$ is a scalar multiple of $b_{j,i}(g)$. Thus, we can write \[ a_{j,i}(g) = c_{j,i}(g)b_{j,i}(g) \] for some unique $c_{j,i}(g) \in A$. Let $e_1, \ldots, e_m$ be the standard basis of $A^m$. We define a map $\gamma : \Gamma \to GL_m(A)$ by \[ \gamma(g)(e_i) = \sum_{j=1}^{m} c_{j,i}(g)e_j. \] By the properties of the functions $b_{j,i}$, it follows that $\gamma$ is a homomorphism. The reduction of $\gamma$ is independent of $\rho$ because the coefficients $\bar{c}_{j,i}(g)$ satisfy the equation \[ \bar{a}_{j,i}(g) = \bar{c}_{j,i}(g)\bar{b}_{j,i}(g) \] and $\bar{a}_{j,i}(g)$ only depends on $\bar{\rho}$. The map \[\mathrm{Lift}_{\bar{\rho}}^{\rho_N}(A) \to \mathrm{Lift}_{\bar{\gamma}}(A)\] is given by $\rho \mapsto \gamma$. The inverse map is given by equation $a_{j,i}(g) = c_{j,i}(g)b_{j,i}(g)$.
\end{proof}

\begin{lemma}\label{lemmaProfiniteStabilizerClosed}
Let $A \in \mathcal{C}_{\mathcal{O}}$, and let $\rho : N \to GL_m(A)$ be a continuous representation. Then, the subgroup $\Gamma_0 = \{ g \in \Gamma \mid g.\tau = \tau \}$ is closed.
\end{lemma}

\begin{proof}
Let $\rho_e : N \to GL_m(A/\mathfrak{m}_A^{e})$, and let \[\Gamma_e = \{ g \in \Gamma \mid g.\tau_e = \tau_e \}.\] Then, $\Gamma_0 = \bigcap_{e \geq 1} \Gamma_e$. Thus, it suffices to prove that $\Gamma_e$ is closed.

The map $\rho_e$ has open kernel $K_e \subseteq N$. Since $N$ is a closed normal subgroup of $\Gamma$ and $K_e \subseteq N$ is an open subgroup, there exists an open subgroup $\Omega_e$ of $\Gamma$ such that $\Omega_e \cap N = K_e$. For any $g \in \Omega_e$ and $n \in N$, we have that \[g^{-1}ng \in \Omega_e n \Omega_e \cap N = \Omega_e \cap N = K_e.\] Thus, $\Omega_e \subseteq \Gamma_e$ and $\Gamma_e$ is an open subgroup of $\Gamma$. In particular, $\Gamma_e$ is closed.
\end{proof}

\begin{lemma}\label{lemmaTopologicallyFinitelyGeneratedAbsolutelyIrreducibleStabilizer}
Recall that $\ell$ is coprime to the pro-order of $N$. If $N$ is topologically finitely generated and $\tau : N \to GL_m(\mathcal{O})$ is absolutely irreducible, then the subgroups $\Gamma_0$ and $\Gamma_\tau$ are open subgroups of $\Gamma$ where $\Gamma_0$ is as in Lemma~\ref{lemmaProfiniteStabilizerClosed} and $\Gamma_\tau$ is stabilizer of the isomorphism class of $\tau$ as described at the start of the section.
\end{lemma}

\begin{proof}
If $N$ is topologically finitely generated, then there are only finitely many continuous homomorphisms \[ N \to GL_m(k). \] In particular, the reductions of the conjugates $g.\tau$ for $g \in \Gamma$ live in the finite set \[\mathrm{Hom}(N,GL_m(k)).\] Since $N$ is prime to $\ell$, there is a unique deformation class of lifts in $\mathrm{Lift}_{g.\bar{\tau}}(\mathcal{O})$. Note that every element in the same deformation class is isomorphic. Thus, the set of isomorphism classes of conjugates $g.\tau$ is finite. Hence, $\Gamma_\tau \subseteq \Gamma$ is of finite index.

If $g \in \Gamma_\tau$, then there exists $a_g \in GL_m(\mathcal{O})$ such that \[\tau(g^{-1}ng) = a_g^{-1}\tau(n)a_g.\] Thus, we have a map \[\phi : \Gamma_\tau \to \mathrm{Perm}(\tau(N))\] given by $g \mapsto (x \mapsto a_g^{-1}xa_g)$. If $\tau(g) = \tau(h)$, then for all $n \in N$, we have that \[ a_g^{-1}\tau(n)a_g = a_h^{-1}\tau(n)a_h.\] Since $\tau$ is absolutely irreducible, we find that $a_{g} a_{h}^{-1} \in \mathcal{O}^{\times}$. Hence, $a_h^{-1}a_g \in \mathcal{O}^\times$ and $h^{-1}g \in \Gamma_0$ and $g\Gamma_0 = h\Gamma_0$. Similarly, if $h^{-1}g \in \Gamma_0$, then \[a_g^{-1}\tau(n)a_g = \tau(g^{-1}ng) = \tau(h^{-1}g(g^{-1}ng)g^{-1}h) = \tau(h^{-1}nh) = a_h^{-1}\tau(n)a_h.\] Hence, if $h^{-1}g \in \Gamma_0$, then $\phi(g) = \phi(h)$. Consequently, $\phi$ defines an injection \[\Gamma_{\tau}/\Gamma_0 \hookrightarrow \mathrm{Perm}(\tau(N)).\]

Since $\Gamma_\tau \subseteq \Gamma$ is of finite index and $\Gamma_0 \subseteq \Gamma_\tau$ is a closed subgroup of finite index, we find that $\Gamma_0 \subseteq \Gamma$ is open. Since $\Gamma_0 \subseteq \Gamma_\tau$, we find that $\Gamma_\tau$ is also open.
\end{proof}

\begin{lemma}\label{lemmaTatesTheoremInput}
Assume that the short exact sequence \[ 1 \to N \to \Gamma \to \Gamma/N \to 1 \] is split, and assume that for all open subgroups $\Omega \subseteq \Gamma/N$, we have that \[H^2(\Omega, \mathbb{Q}/\mathbb{Z}) = 0.\] Let $\bar{\tau} : N \to GL_m(k)$ be an absolutely irreducible representation over $k$ and let \[\tau : N \to GL_m(\mathcal{O})\] be a lift of $\bar{\tau}$ over $\mathcal{O}$. Assume that $\Gamma_\tau \subseteq \Gamma$ is an open subgroup. Then, there exists a finite extension $(\mathcal{O}',k')$ of $(\mathcal{O},k)$ such that $\tau$ extends to a representation of $\Gamma_{\tau}$ over $\mathcal{O}'$ with finite image.
\end{lemma}

\begin{proof}
Since $\Gamma_\tau$ is the stabilizer of the isomorphism class of $\tau$, for each $g \in \Gamma_\tau$, there exists $a_g \in GL_m(\mathcal{O})$ such that the equation \[ \tau(g^{-1}ng) = a_g^{-1}\tau(n)a_g \] holds for all $n \in N$. By Lemma~\ref{lemmaProfiniteStabilizerClosed}, the subgroup $\Gamma_0 = \{g \in \Gamma \mid g.\tau = \tau \}$ is closed. The image of $\tau$ is finite by the prime to $\ell$ assumption, so $\Gamma_0 \subseteq \Gamma_\tau$ is of finite index. Thus, we may assume that ${\{a_g\}}_{g \in \Gamma_\tau}$ is finite and that the element $a_g$ only depends on the coset $g\Gamma_0$. In which case, the function $a : \Gamma_\tau \to GL_m(\mathcal{O})$ given by $a(g) = a_g$ is continuous.

Let $T \subseteq \Gamma_\tau$ be the image of a continuous splitting of the quotient map \[\Gamma_\tau \to \Gamma_{\tau}/N.\] Consider the composition \[ \delta_0 : T \hookrightarrow \Gamma_\tau \xrightarrow{a} GL_m(\mathcal{O}) \to PGL_m(\bar{\mathbb{Q}}_\ell). \] Since $\tau$ is absolutely irreducible, $\delta_0$ is a homomorphism. Moreover, $\delta_0$ has open kernel. We now try to lift $\delta_0 : T \to PGL_m(\bar{\mathbb{Q}}_\ell)$ along \[SL_m(\bar{\mathbb{Q}}_\ell) \cdot \mu_{\infty}(\bar{\mathbb{Q}}_\ell) \to PGL_m(\bar{\mathbb{Q}}_\ell).\] Let $\delta_1 : T \to SL_m(\bar{\mathbb{Q}}_\ell)$ be a continuous lift of $\delta_0$ that is constant on cosets of $\Gamma_0 \cap T$. Since \[ \ker(SL_m(\bar{\mathbb{Q}}_\ell) \cdot \mu_\infty(\bar{\mathbb{Q}}_\ell) \to PGL_m(\bar{\mathbb{Q}}_\ell)) \] is the subgroup consisting of the matrices $\mu_\infty(\bar{\mathbb{Q}}_\ell) \cdot I_m$ where $I_m \in SL_m(\bar{\mathbb{Q}}_\ell)$ is the identity matrix, the obstruction to lifting lies in $H^2(T, \mathbb{Q}/\mathbb{Z})$. Let $\alpha \in Z^2(T,\mu_{\infty}(\bar{\mathbb{Q}}_\ell))$ be the corresponding $2$-cocycle. Since $T \cong \Gamma_\tau/N$ and $\Gamma_\tau \subseteq \Gamma$ is open, we have that $H^2(T,\mathbb{Q}/\mathbb{Z}) = 0$. Thus, there exists a continuous function $f : T \to \mathbb{Q}/\mathbb{Z}$ such that \[ \alpha(g,h) = g.f(h) - f(gh) + f(g).\] Since the domain of $f$ is compact and the codomain is discrete, the image of $f$ is contained in $\frac{1}{D}\mathbb{Z}/\mathbb{Z}$ for some $D \geq 1$. It follows that $\delta_0$ lifts to a homomorphism \[\delta : T \to SL_m(\bar{\mathbb{Q}}_\ell) \cdot \mu_D(\bar{\mathbb{Q}}_\ell).\] This map has values in $GL_m(\mathcal{O}')$ for any $\mathcal{O}'$ containing $\mathcal{O}$, the $m$-th roots of ${\det(a_g)}^{-1}$ for $g \in T$, and $\mu_D(\bar{\mathbb{Q}}_\ell)$. We extend $\tau$ to $\Gamma_\tau$ by defining $\tau(g) = \delta(g)$ for $g \in T$. By {\cite[Lemma 2.4.1]{MR4717077}}, the extension has finite image.
\end{proof}

\begin{lemma}\label{lemmaFreeProfiniteGroupsExtending}
Assume that the short exact sequence \[ 1 \to N \to \Gamma \to \Gamma/N \to 1 \] is split, and assume that $\Gamma/N$ is a free profinite group. Let $\bar{\tau} : N \to GL_m(k)$ be an absolutely irreducible representation over $k$ and let \[\tau : N \to GL_m(\mathcal{O})\] be a lift of $\bar{\tau}$ over $\mathcal{O}$. Assume that $\Gamma_\tau \subseteq \Gamma$ is an open subgroup. Then, there exists a finite extension $(\mathcal{O}',k')$ of $(\mathcal{O},k)$ such that $\tau$ extends to a representation of $\Gamma_{\tau}$ over $\mathcal{O}'$ with finite image.
\end{lemma}

\begin{proof}
By the profinite Nielsen-Schreier theorem, open subgroups of free profinite groups are also free profinite {\cite[Theorem 3.6.2]{MR2599132}}. Thus, $\Gamma_\tau/N$ is a free profinite group. By the same argument as in Lemma~\ref{lemmaTatesTheoremInput}, we may assume that the set ${\{ a_g \}}_{g \in \Gamma_\tau}$ is finite with the value of each $a_g$ only depending on the coset $g\Gamma_0$, where each $a_g$ has finite order determinant and satisfies the equation $\tau(g^{-1}ng) = a_g^{-1}\tau(n)a_g$ for all $n \in N$ and $g \in \Gamma_\tau$. We then extend $\tau$ to $\Gamma_\tau$, by letting $\tau(g) = a_g$ for each generator of the free profinite group $\Gamma_\tau/N \hookrightarrow \Gamma_\tau$. By {\cite[Lemma 2.4.1]{MR4717077}}, the extension has finite image.
\end{proof}

\begin{definition}
We say that a field $F$ satisfies Tate's theorem if for all open subgroups $\Omega \subseteq \Gamma_F$, we have that $H^2(\Omega, \mathbb{Q}/\mathbb{Z}) = 0$.
\end{definition}

\begin{lemma}\label{lemmaTatesTheoremExamples}
Finite, local, and global fields satisfy Tate's theorem.
\end{lemma}

\begin{proof}
The absolute Galois group of a finite field is isomorphic to $\widehat{\mathbb{Z}}$, and \[H^2(\widehat{\mathbb{Z}}, \mathbb{Q}/\mathbb{Z}) = 0.\] See {\cite[Theorem 4]{MR450201}} for local and global fields, and note that finite extensions of local fields are local fields, and likewise for global fields.
\end{proof}

\begin{definition}
A smooth, geometrically connected variety $X$ over a field $F$ is called a Godeaux-Serre variety if the geometric fundamental group $\pi_1(X_{\bar{F}})$ is finite.
\end{definition}

\begin{theorem}\label{GodeauxSerreLiftingDecomposition}
Let $X$ be a Godeaux-Serre variety over a field satisfying Tate's theorem, and assume the fundamental exact sequence \[ 1 \to \pi_1(X_{\bar{F}}) \to \pi_1(X) \to \Gamma_F \to 1 \] is split. We write $\Gamma = \pi_1(X)$ and $N = \pi_1(X_{\bar{F}})$. Then, for any residual representation \[ \bar{\rho} : \Gamma \to GL_n(\bar{\mathbb{F}}_\ell) \] with $\ell$ not dividing the order of $N = \pi_1(X_{\bar{F}})$, there exists a pair $(\mathcal{O},k)$ such that $\bar{\rho}$ factors through \[ GL_n(k) \hookrightarrow GL_n(\bar{\mathbb{F}}_\ell) \] and for any finite extension $(\mathcal{O}',k')$ of $(\mathcal{O},k)$, we have a decomposition of \[ \mathrm{Lift}_{\bar{\rho}}^{\rho_N} : \mathcal{C}_{\mathcal{O}'} \to \mathrm{Set} \] as follows: there exists absolutely irreducible $N$-representations \[ \tau_i : N \to GL_{n_i}(\mathcal{O}) \subseteq GL_{n_i}(\mathcal{O}') \] for $1 \leq i \leq r$ and Galois representations \[ \bar{\gamma}_i : \Gamma_{\tau_i}/N \to GL_{m_i}(k) \subseteq GL_{m_i}(k')\] such that \[ \mathrm{Lift}_{\bar{\rho}}^{\rho_N} \simeq \prod_{i = 1}^{r} \mathrm{Lift}_{\bar{\gamma_i}} \times {(\widehat{GL}_{m_i})}^{[\Gamma : \Gamma_{\tau_i}] - 1}. \]
\end{theorem}

\begin{proof}
By Lemma~\ref{lemmaAbsolutelySemiSimple}, we can find a finite field over which $\bar{\rho}$ is defined and such that the resulting representations is $N$-absolutely semisimple. By Lemma~\ref{lemmaTopologicallyFinitelyGeneratedAbsolutelyIrreducibleStabilizer}, the stabilizer of any absolutely irreducible representation of $N$ is an open subgroup.

The $\tau_i$ are the absolutely irreducible representations corresponding to representatives of the $\Gamma$-orbits of $N$-isotypic components. We then apply Proposition~\ref{propositionDisjointDecomposition} to decompose the lifting functors based on the $\Gamma$-orbits of $N$-isotypic components, apply Proposition~\ref{propositionUniqueOrbitIsotypic} to decompose the lifting functors based on the isotypic component representatives of the $\Gamma$-orbits of isotypic components, and then apply Proposition~\ref{propositionExtendableGaloisReduction} and Lemma~\ref{lemmaTatesTheoremInput} to associate the Galois representations with the $N$-isotypic components. Note that we also identify $\widehat{\mathrm{Cent}}{(\rho_{0,N})}$ of Proposition~\ref{propositionUniqueOrbitIsotypic} with $\widehat{GL}_{m}$ where $m$ is the multiplicity of the absolutely irreducible representation of the $N$-isotypic component.
\end{proof}

\begin{proposition}\label{propositionGodeauxSerreLifting}
Let $X$ be a Godeaux-Serre variety over a field $F$ with a split fundamental exact sequence. 

Assume $F$ satisfies one of the following:
\begin{itemize}
\item $F$ is a local field,
\item $F$ is a finite field,
\item $F = K(t)$ where $K$ is algebraically closed,
\item $F$ satisfies Tate's theorem, and for every $m \geq 1$, and for every open subgroup $\Omega \subseteq \Gamma_F$, every Galois representation \[\bar{\gamma} : \Omega \to GL_m(\bar{\mathbb{F}}_\ell)\] lifts to characteristic zero.
\end{itemize}

Then, for all $\ell$ not dividing $\# \pi_1(X_{\bar{F}})$, every representation \[ \bar{\rho} : \pi_1(X) \to GL_n(\bar{\mathbb{F}}_\ell) \] lifts to characteristic zero.
\end{proposition}

\begin{proof}
By Lemma~\ref{lemmaTatesTheoremExamples}, finite and local fields are fields $F$ satisfying Tate's theorem. Moreover, if $F$ is a finite or local field, then for every $m \geq 1$ and every open subgroup $\Omega \subseteq \Gamma_F$, every Galois representation \[ \bar{\gamma} : \Omega \to GL_m(\bar{\mathbb{F}}_\ell) \] lifts to characteristic zero. This case is immediate by Theorem~\ref{GodeauxSerreLiftingDecomposition}.

If $F = K(t)$ where $K$ is algebraically closed, then $\Gamma_F$ is a free profinite group {\cite{MR1800587,MR1334484}}. By the profinite Nielsen-Schreier theorem, so are its open subgroups {\cite[Theorem 3.6.2]{MR2599132}}. Freeness will allow you to extend absolutely irreducible $N$-representations $\bar{\tau}$ to the stabilizer of the isomorphism class $\Gamma_{\bar{\tau}}$  by Lemma~\ref{lemmaFreeProfiniteGroupsExtending} as required in Proposition~\ref{propositionExtendableGaloisReduction}, and then we can apply the proof of Theorem~\ref{GodeauxSerreLiftingDecomposition} since we only assumed Tate's theorem to show the existence of the extensions.
\end{proof}

\subsection{de Rham Representations}

Let $X$ be a Godeaux-Serre variety over a number field or $\ell$-adic number field $F$ with $\ell$ not dividing $\# \pi_1(X_{\bar{F}})$. Let $\Gamma = \pi_1(X_F)$, and let $N = \pi_1(X_{\bar{F}})$. Assume that the fundamental exact sequence \[ 1 \to N \to \Gamma \to \Gamma_F \to 1 \] is split, so that $\Gamma \cong N \rtimes \Gamma_F$. Throughout, we'll write $L = \mathcal{O}[1/\ell]$. 

\begin{lemma}\label{lemmaDisjointDeRham}
Proposition~\ref{propositionDisjointDecomposition} preserves de Rham representations in the sense that under the correspondence \[ \mathrm{Lift}_{\bar{\rho}}^{\rho_N} \simeq \mathrm{Lift}_{\bar{\rho}_1}^{\rho_{1,N}} \times \mathrm{Lift}_{\bar{\rho}_2}^{\rho_{2,N}} \] if $\rho \in \mathrm{Lift}_{\bar{\rho}}^{\rho_N}(\mathcal{O})$ corresponds to $(\rho_1,\rho_2)$, then $\rho|_{\Gamma_F} \otimes \mathcal{O}[1/\ell]$ is de Rham if and only if ${\rho_1}|_{\Gamma_F} \otimes \mathcal{O}[1/\ell]$ and ${\rho_2}|_{\Gamma_F} \otimes \mathcal{O}[1/\ell]$ are de Rham.
\end{lemma}

\begin{proof}
Recall the notation that \[ \rho_i : \Gamma \to GL(V_i) \] and that \[ \rho : \Gamma \to GL(V) \] where $V = V_1 \oplus V_2$ is the representation $\rho = \rho_1 \oplus \rho_2$. We have \[ D_{\mathrm{dR}}(V_L) = D_{\mathrm{dR}}({(V_1)}_L \oplus {(V_2)}_L) \cong D_{\mathrm{dR}}({(V_1)}_L) \oplus D_{\mathrm{dR}}({(V_2)}_L).\] The claim follows by comparing dimensions.
\end{proof}

\begin{lemma}\label{lemmaUniqueOrbitDeRham}
Proposition~\ref{propositionUniqueOrbitIsotypic} preserves de Rham representations in the sense that under the correspondence \[ \mathrm{Lift}_{\bar{\rho}}^{\rho_N} \simeq \mathrm{Lift}_{\bar{\rho}_0}^{\rho_{0,N}} \times {\widehat{\mathrm{Cent}}(\rho_{0,N})}^{[\Gamma : \Gamma_{\bar{\tau}_0}]-1} \] if $\rho \in \mathrm{Lift}_{\bar{\rho}}^{\rho_N}(\mathcal{O})$ corresponds to $(\rho_0, {(c_\alpha)}_{\alpha \in (\Gamma/\Gamma_{\bar{\tau}_0})\setminus \{\Gamma_{\bar{\tau}_0}\}})$, then $\rho|_{\Gamma_F} \otimes \mathcal{O}[1/\ell]$ is de Rham if and only if $\rho_0|_{\Gamma_F} \otimes \mathcal{O}[1/\ell]$ is de Rham.
\end{lemma}

\begin{proof}
Let $\rho : \Gamma \to GL(V)$, and let $\rho_0 : \Gamma_{\tau_0} \to GL(V_0)$. Then, \[ V_L \cong \mathrm{Ind}_{\Gamma_{\bar{\tau}_0}}^{\Gamma}({(V_0)}_L).\] The intersection of the conjugates of $\Gamma_{\bar{\tau}_0}$ is a finite index normal subgroup where $V_L$ decomposes as a direct sum of Galois conjugates of ${(V_0)}_L$ from which the same argument as in Lemma~\ref{lemmaDisjointDeRham} concludes the proof.
\end{proof}

\begin{lemma}\label{lemmaExtendableDeRham}
Assume that the extension of $\tau$ to $\Gamma$ in Prosition~\ref{propositionExtendableGaloisReduction} has finite image. Then, Proposition~\ref{propositionExtendableGaloisReduction} preserves de Rham representations in the sense that under the correspondence \[ \mathrm{Lift}_{\bar{\rho}}^{\rho_N} \simeq \mathrm{Lift}_{\bar{\gamma}} \] if $\rho \in \mathrm{Lift}_{\bar{\rho}}^{\rho_N}(\mathcal{O})$ corresponds to $\gamma \in \mathrm{Lift}_{\bar{\gamma}}(\mathcal{O})$, then $\rho|_{\Gamma_F} \otimes \mathcal{O}[1/\ell]$ is de Rham if and only if $\gamma\otimes \mathcal{O}[1/\ell]$ is de Rham.
\end{lemma}

\begin{proof}
Let $\tau : \Gamma \to GL(W)$ be the extension of $\tau$ to $\Gamma$, let $\rho : \Gamma \to GL(V)$, and let $\gamma : \Gamma_F \to GL(V_0)$. Then, $V_L \cong {(V_0)}_L \otimes W_L$, and so \[ D_{\mathrm{dR}}(V_L) \cong D_{\mathrm{dR}}({(V_0)}_L) \otimes D_{\mathrm{dR}}(W_L).\] Since $\tau$ has finite image, $W_L$ is de Rham. The claim follows by comparing dimensions.
\end{proof}

\begin{theorem}\label{theoremPreserveDeRham}
Theorem~\ref{GodeauxSerreLiftingDecomposition} preserves de Rham representations in the sense that under the correspondence \[\mathrm{Lift}_{\bar{\rho}}^{\rho_N} \simeq \prod_{i = 1}^{r} \mathrm{Lift}_{\bar{\gamma}_i} \times {(\widehat{GL}_{m_i})}^{[\Gamma : \Gamma_{\tau_i}]-1} \] if $\rho \in \mathrm{Lift}_{\bar{\rho}}^{\rho_N}(\mathcal{O})$ corresponds to \[{(\gamma_i, {(c_{i,j})}_{j = 1}^{[\Gamma : \Gamma_{\tau_i}] - 1})}_{i = 1}^{r} \in \prod_{i = 1}^{r} \mathrm{Lift}_{\bar{\gamma_i}}(\mathcal{O}) \times {(\widehat{GL}_{m_i}(\mathcal{O}))}^{[\Gamma : \Gamma_{\tau_i}] - 1},\] then $\rho|_{\Gamma_F} \otimes \mathcal{O}[1/\ell]$ is de Rham if and only if each $\gamma_i \otimes \mathcal{O}[1/\ell]$ is de Rham.
\end{theorem}

\begin{proof}
This combines Lemmas~\ref{lemmaDisjointDeRham},~\ref{lemmaUniqueOrbitDeRham}, and~\ref{lemmaExtendableDeRham}. We note that Lemma~\ref{lemmaTatesTheoremInput} ensures the finite image assumption of Lemma~\ref{lemmaExtendableDeRham} is satisfied.
\end{proof}

\begin{corollary}
If $F$ is a finite extension of $\mathbb{Q}_\ell$ and $\ell$ is a prime which does not divide the order of $\pi_1(X_{\bar{F}})$, then every continuous representation \[ \bar{\rho} : \pi_1(X) \to GL_n(\bar{\mathbb{F}}_\ell) \] admits a characteristic zero lift that is de Rham.
\end{corollary}

\begin{proof}
By {\cite[Theorem 1.5(iii)]{MR3592758}}, if a local system is de Rham at a classical point, then it is de Rham. Since $\pi_1(X_{\bar{F}})$ is finite, we can check this by showing the $\Gamma_F$ representation induced by any continuous splitting is de Rham. By Theorem~\ref{theoremPreserveDeRham}, it suffices to show that residual representations $\bar{\gamma}_i$ of $\Gamma_{F_i}$ for finite extension $F_i/F$ admit de Rham lifts. Emerton-Gee show the existence of crystalline lifts {\cite[Theorem 1.2.2]{MR4529886}}. Thus, $\bar{\rho}$ admits a characteristic zero lift which is de Rham.
\end{proof}

\begingroup
\raggedright{}
\printbibliography{}
\endgroup{}
\end{document}